\documentclass[10pt,a4paper]{amsart}
\usepackage{amsmath,amssymb,amsthm,amscd,esint,mathtools}
\usepackage{enumitem}
\usepackage[colorlinks=true,linkcolor=blue,citecolor=blue,urlcolor=blue]{hyperref}

\newtheorem{theorem}{Theorem}[section]
\newtheorem{lemma}[theorem]{Lemma}

\newtheorem{proposition}[theorem]{Proposition}

\theoremstyle{definition}

\theoremstyle{remark}

\numberwithin{equation}{section}
\numberwithin{theorem}{section}

\DeclareMathOperator{\vol}{Vol}

\DeclareMathOperator{\osc}{osc}

\DeclareMathOperator{\PSH}{PSH}
\DeclareMathOperator{\Amp}{Amp}

\DeclareMathOperator{\MA}{MA}

\newcommand{\ddc}{dd^c}
\newcommand{\R}{\mathbb R}
\newcommand{\C}{\mathbb C}

\begin{document}

\title[Continuity of Monge--Amp\`ere potentials]{Continuity of Monge--Amp\`ere potentials in semipositive big classes: dimension two}

\author{Quang-Tuan Dang, Lei Zhang and Bin Zhou}
		\address{Yau Mathematical Sciences Center, Tsinghua University, Beijing 100084}
		\email{dangquangtuan10@gmail.com $\&$ dangqt@mail.tsinghua.edu.cn}
        \address{School of Mathematics and Statistics, Jiangsu Normal University, Xuzhou, 221009}
        \email{leizizhang1992@163.com}
        \address{School of Mathematical Sciences, Peking University, Beijing 100871}
        \email{bzhou@pku.edu.cn}
	
	\date{\today}

\begin{abstract}
Let \(X\) be a compact K\"ahler surface, and let \(\theta\) be a smooth closed semipositive real \((1,1)\)-form with \(\int_X\theta^2>0\). 
We give a  proof of global continuity for Monge--Amp\`ere potentials
with $L^p$ densities, $p>1$, by constructing a local barrier along the null curves of $\theta$. As a
consequence, the $\theta$-plurisubharmonic envelope of every continuous obstacle is continuous.
\end{abstract}
\maketitle
\section{Introduction}
Complex Monge–Ampère equations have played an important role in K\"ahler
geometry since Yau’s solution to the Calabi conjecture~\cite{yau1978ricci}. 
In connection with the Minimal Model Program, the search for singular K\"ahler--Einstein metrics naturally leads to the study of degenerate complex Monge--Ampère equations; see~\cite{eyssidieux2009singular,song2012canonical,berman2013variational,berman2014kahler,berman2019kahler} and the references therein.

\medskip 
Let $(X,\omega)$ be a compact K\"ahler manifold of complex dimension $n$, and let $\theta$ be a smooth closed real $(1,1)$-form representing a big cohomology class $\alpha$.  
Let $\Amp(\alpha)$ denote the ample locus of $\alpha$. Set $E=X\setminus \Amp(\alpha)$.
Fix $1<p<\infty$ and $0\le F\in L^p(X,\omega^n)$ with $\int_XF\omega^n=\vol(\alpha)$.
We consider the normalized complex Monge--Amp\`ere equation
\begin{equation}\label{eq:cma}
 \big\langle(\theta+\ddc\varphi)^n\big\rangle=F\omega^n,
 \qquad \sup_X\varphi=0, \qquad \varphi\in\PSH(X,\theta),
\end{equation} where $\ddc=\sqrt{-1}\partial\bar\partial$, 
 $\PSH(X,\theta)$ denotes the set of $\theta$-plurisubharmonic (psh) functions
and the left hand side denotes the non-pluripolar product in the sense of Boucksom, Eyssidieux, Guedj, and Zeriahi~\cite{boucksom2010monge}. For $h\in C^0(X,\R)$ we write
$$P_\theta(h)=\bigl(\sup\{v\in\PSH(X,\theta):v\le h\}\bigr)^*,\qquad V_\theta=P_\theta(0),$$
where the star denotes the upper semicontinuous regularization. By \cite[Theorems~3.1 and~4.1]{boucksom2010monge}, \eqref{eq:cma} has a unique solution of full Monge--Amp\`ere mass and $V_\theta-C\le\varphi\le V_\theta$ for some $C>0$. If $\theta\ge0$, then $V_\theta=0$, $\vol(\alpha)=\int_X\theta^n$, and $\varphi$ is bounded. Since $\theta+\ddc\varphi\ge0$ and $\varphi$ is bounded, the Monge--Amp\`ere measure of $\varphi$ is defined in the sense of Bedford and Taylor \cite{bedford1982new}. In a nef and big class, a full-mass potential with minimal singularities has zero Lelong numbers; cf.~\cite{darvas2018singularity}.

For a semipositive big form, Demailly and Pali proved that the normalized solution $\varphi$ of \eqref{eq:cma} is continuous outside an analytic subset \cite[Theorem~1.2(A)]{demailly2010degenerate}. On the ample locus, \cite[Theorem~D and Section~6]{demailly2014holder} gives
\begin{eqnarray}\label{eq:ampleholder}
 \varphi\in C^{0,\gamma}_{\rm loc}(\Amp(\alpha)),\qquad
 0<\gamma<\frac{2}{1+n p'},\qquad p'=\frac{p}{p-1}.
\end{eqnarray}
More precisely, for every compact subset \(K\Subset\operatorname{Amp}(\alpha)\), the restriction \(\varphi|_K\) is H\"older continuous with the exponent \(\gamma\), with a H\"older constant that may depend on \(K\).

Regularity on the ample locus also holds for certain singular densities. 
If $F\geq0$ is integrable, has the prescribed mass and satisfies $F\leq e^{-\chi}$ almost everywhere for a quasi-psh function $\chi$, then the normalized full-mass solution is continuous on $\Amp(\alpha)\setminus E_1(\chi)$, cf. \cite[Theorem~1.1]{dang2022-continuity} and \cite[Theorem~1.1]{dang2023-continuity}. For measures of the form $e^{-\psi}\mu$, where $\psi$ is quasi-plurisubharmonic and $\mu$ is H\"older continuous on normalized $\omega$-plurisubharmonic functions, the first author, Do and Pham obtained a modulus of continuity on every relatively compact subset of $\Amp(\alpha)\setminus\{\psi=-\infty\}$ \cite[Theorem~1.1]{DangDoPham26-modulus-big}. For the envelope $V_\theta$ associated with a general smooth representative $\theta$ of a big class, the distributional Laplacian is locally bounded on $\Amp(\alpha)$ \cite[Theorem~1.1]{DiNezza2024-envelope}. If in addition $\alpha$ is nef, then $V_\theta$ is locally $C^{1,1}$ on $\Amp(\alpha)$ \cite[Theorem~1.3]{CTW18-regularity}.

The question we address is whether $\varphi$ is continuous across $E$.
Suppose $f:X\to\mathbb P^N$ is locally birational onto its image
and $\theta=f^*\omega_M$ for a K\"ahler form $\omega_M$ on a neighborhood
of $f(X)$. In this setting, Zhang \cite[Theorem~1.1(3)]{zhang06-degenerate} and Dinew--Zhang
\cite[Theorem~1.3(3)]{dinew2010satbility} proved the global continuity for $L^p$ densities with respect to a smooth volume form on $X$ when $n\geq2$.
Guedj, Guenancia, and Zeriahi solved the local Dirichlet problem on singular K\"ahler spaces and proved continuity of K\"ahler--Einstein potentials at isolated singularities; cf. \cite[Theorem~A and Corollary~B]{GGZ23-continuity}.
Cho and Choi proved continuity for bounded solutions with $L^p$ density, $p>1$, on reduced, locally irreducible
compact K\"ahler spaces and treated pullbacks of K\"ahler forms under
modifications of normal compact K\"ahler spaces
\cite[Theorems~1.3 and~4.2]{ChoChoi25-continuity}. 
In the Hermitian setting, the first author proved a global continuity
result for the pullback of a Hermitian metric under a log resolution of
a compact variety with log terminal singularities \cite[Theorem~B]{dang2026-regularity}.

Eyssidieux, Guedj and Zeriahi showed that the continuous approximation
 property implies continuity of solutions for measures satisfying a capacity domination condition \cite[Theorem~2.1 and Definition~2.2]{eyssidieux2009singular}.  
 The viscosity and approximation arguments of \cite{eyssidieux2011viscosity,eyssidieux2015continuous} give
continuity on the ample locus and ask whether the approximants are
continuous on all of $X$. For subvarieties of projective manifolds equipped with a Hodge form, Coman, Guedj and Zeriahi \cite[Corollary~C]{coman2013extension} obtained decreasing smooth
approximations. Cho and Choi proved the smooth
approximation property on resolutions of normal compact K\"ahler spaces
for the pullback of a K\"ahler form \cite[Theorem~5.5]{ChoChoi25-continuity}.

 In dimension two we prove global continuity for every smooth semipositive and big form, without assuming a global pullback representation.

\begin{theorem}\label{thm:surface}
Let $X$ be a compact K\"ahler surface and let $\theta$ be a closed smooth real $(1,1)$-form such that $\theta\ge0$ and $\int_X\theta^2>0$. Fix $1<p<\infty$ and $0\le F\in L^p(X,\omega^2)$ with $\int_XF\omega^2=\vol([\theta])$. Then the normalized solution of \eqref{eq:cma} is continuous on $X$. Moreover, for every $h\in C^0(X,\R)$, the envelope $P_\theta(h)$ is continuous on $X$.
\end{theorem}

In \cite[Theorem A (i)]{Qin2026-approximation}, Qin proved that every $\theta$-psh function is the decreasing limit of smooth $\theta$-psh functions when the
non-K\"ahler locus has a complex dimension at most one. This covers the surface case considered
here. Together with Lemma~\ref{lem:monotone}, this gives the continuity of the solution in Theorem \ref{thm:surface}.
The continuity of the envelopes also follows from \cite[Theorem 3.8]{guedj2019plurisubharmonic}. We give a direct geometric
proof by constructing a local barrier along the null curves and descending a plurisubharmonic
function through their contraction. In higher dimensions, Qin’s examples \cite[Theorem A (i)]{Qin2026-approximation}
show that the smooth approximation property (cf. \cite[Def. 2.2]{eyssidieux2009singular}) can fail even for H\"older continuous potentials.

\medskip

We now outline the proof of Theorem~\ref{thm:surface}. The proof uses comparison in the fixed semipositive class and the geometry of the null locus. Lemma~\ref{lem:monotone} gives uniform convergence of bounded decreasing $\theta$-plurisubharmonic approximations to the solution of \eqref{eq:cma}. Proposition~\ref{prop:equivalence} then relates the continuity of solutions to continuity of the obstacle envelopes. The corresponding equivalence between continuous envelopes, continuous decreasing approximation, and continuity for bounded densities was proved in \cite[Theorem~3.8]{guedj2019plurisubharmonic}. 
Here, the envelope direction uses the contact-set identity \cite[Corollary~3.4(i)]{di2021-contact}.

By \cite[Theorem~1.1]{collins2015kahler}, on a surface the set $E$ is the union of the curves $C$ with $\int_C\theta=0$. Semipositivity implies that $\theta$ vanishes in their tangent directions. The negative definite intersection matrix gives an effective divisor on a resolution which has a positive curvature near the exceptional configuration. A sufficiently small positive power of its squared section norm yields a continuous function $q$ satisfying
$$q\ge0,\qquad q|_Y=0,\qquad \ddc q\ge\theta$$
near each connected exceptional configuration $Y$. Grauert's contraction and the local extension theorem for plurisubharmonic functions give decreasing smooth approximations of $\varphi+q$ near $Y$. Lemma~\ref{lem:contract} combines these approximations with Lemma~\ref{lem:monotone} to prove continuity at every point of $Y$.

Let $u$ be a bounded quasi-plurisubharmonic function and put
\begin{eqnarray}\label{eq:jump}
 u_*(x)=\lim_{r\downarrow0}\inf_{B_\omega(x,r)}u,\qquad
 J_u(x)=u(x)-u_*(x).
\end{eqnarray}
Since $E$ is a proper analytic subset of $X$, it has empty interior and Lebesgue measure zero. Hence, for every $x\in E$ and every $r>0$, the set $B_\omega(x,r)\setminus E$ is nonempty and dense in $B_\omega(x,r)$. For $y\in E$,
the mean value inequality for plurisubharmonic functions and upper semicontinuity of $u$ give
$$u(y)=\limsup_{z\to y,\,z\notin E}u(z).$$
It follows that, for every ball $B_\omega(x,r)$ centered at a point $x\in E$, both the supremum and the infimum of $u$ over $B_\omega(x,r)$ can be computed on $B_\omega(x,r)\setminus E$. Consequently,
$$J_u(x)=\lim_{r\downarrow0}\osc_{B_\omega(x,r)\setminus E}u.$$

\subsection*{Acknowledgments.}
We thank Professor Mihai P\u{a}un for his lectures delivered at the Chinese Academy of Sciences in September 2026, from which we learned about Tosatti's work \cite{tosatti26morse}. 
The authors are also grateful to Professor Mihai P\u{a}un for discussions on Tosatti's method and the extension theorem. Q.-T. Dang is supported by  the Shuimu Scholar program of Tsinghua University. L. Zhang is supported by Postdoctoral Fellowship Program of China  GZC20240867. B. Zhou is partially supported by  National Key R$\&$D Program of China 2023YFA009900 and NSFC  Grant 12271008.

\subsection*{AI Disclosure.}
During the preparation and revision of this article, the authors used AI tools to explore the extension argument in Lemma~\ref{lem:contract}. AI tools were also used to assist with English-language editing and to identify possible gaps and inconsistencies in the proofs.
The authors take full responsibility for all mathematical arguments and claims in this paper and for any errors that remain.

\section{Comparison and continuity along the null locus}\label{sec:comparison}
In this subsection, assume that $(X,\omega)$ is a compact K\"ahler manifold of complex dimension $n$, and
$\theta$ is a smooth closed semipositive real $(1,1)$-form with $m=\int_X\theta^n>0$. By \cite[Theorems~3.1 and~4.1]{boucksom2010monge}, the normalized solution of the complex Monge--Amp\`ere equation \eqref{eq:cma} is bounded (see also \cite{kolodziej1998complex,demailly2010degenerate,eyssidieux2009singular,darvas2018monotonicity,DGG23-families,DangZhangZhou26-estimate-big,zhang2026complex}). Let $F\in L^p(X,\omega^n)$ with $p>1$.

For every bounded $u\in\PSH(X,\theta)$, we set
$$\MA_\theta(u)=(\theta+\ddc u)^n,$$
where the product is understood in the Bedford--Taylor sense \cite{bedford1982new}.
\subsection{Uniform convergence}

\begin{lemma}\label{lem:monotone}
Let $u$ be a bounded solution of \eqref{eq:cma}. Suppose that $u_j\in\PSH(X,\theta)\cap L^\infty(X)$ is a sequence that decreases pointwise to $u$. Then $u_j$ converges to $u$ uniformly on $X$.
\end{lemma}
\begin{proof}
\textbf{Step 1. An auxiliary equation with a uniform bound.}
Up to adding a constant, we may assume $-M\le u\le u_j\le0$ for some fixed $M\ge1$. Fix $0<t<1$ and put $B_j:=\{u<u_j-t\}$. Since $u_j-u$ decreases pointwise to $0$ the sets $B_j$ decrease to the empty set. Note that $|\mathbf1_{B_j}F|^p\le |F|^p$ and $F\in L^p(X,\omega^n)$, by the dominated convergence theorem, we obtain
\begin{equation*}
 \|\mathbf1_{B_j}F\|_{L^p(\omega^n)}\longrightarrow0~~\text{and}~~\int_{B_j}F\omega^n\to0.
\end{equation*}
Choose a smooth positive function $G$ such that $\int_XG\omega^n=m$. We take $j\in\mathbb{N}$ so large that
\begin{equation*}
 2t^{-n}\|\mathbf1_{B_j}F\|_{L^p(\omega^n)}\le1
 \qquad\text{and}\qquad
 2t^{-n}\int_{B_j}F\omega^n\le\frac m2.
\end{equation*}
Define
$$
 g_j:=2t^{-n}\mathbf1_{B_j}F+b_jG,\qquad
 b_j:=1-2t^{-n}m^{-1}\int_{B_j}F\omega^n.
$$
Then $g_j\ge0$, $1\ge b_j\ge1/2$. Moreover,
\begin{equation*}
 \int_Xg_j\omega^n
 =2t^{-n}\int_{B_j}F\omega^n+b_jm
 =m
\end{equation*}
and
\begin{equation*}
 \|g_j\|_{L^p(\omega^n)}
 \le 2t^{-n}\|\mathbf1_{B_j}F\|_{L^p(\omega^n)}
 +b_j\|G\|_{L^p(\omega^n)}
 \le 1+\|G\|_{L^p(\omega^n)}.
\end{equation*}
Consider the complex Monge--Amp\`ere equation
$$\MA_\theta(w_j)=g_j\omega^n,\qquad \sup_X w_j=0.$$
By \cite[Theorems~3.1 and~4.1]{boucksom2010monge}, there exists a unique solution $w_j\in \PSH(X,\theta)$ such that $-C\le w_j\le0$, where $C$ depends only on $X,\omega,\theta,n,p$ and $1+\|G\|_p$. Note that the constant $C$ is independent of $t$ and $j$.

\textbf{Step 2. Global comparison.}
Set $$v_j:=(1-t)u_j+tw_j-(M+1)t,\qquad\text{and}\qquad D_j:=\{u<v_j\}.$$
It follows that $v_j\le u_j-t$, so $D_j\subset B_j$. Positivity of the mixed Monge--Amp\`ere measures gives
$$\MA_\theta(v_j)\ge t^n\MA_\theta(w_j)=t^ng_j\omega^n.$$
In particular, on $D_j$, we have
\begin{equation*}
 \MA_\theta(v_j)\ge t^ng_j\omega^n
 =\bigl(2\mathbf1_{B_j}F+t^nb_jG\bigr)\omega^n
 =\bigl(2F+t^nb_jG\bigr)\omega^n.
\end{equation*}
Since $u$ and $v_j$ are bounded $\theta$-plurisubharmonic functions, the comparison principle \cite[Corollary~2.3, Remark~2.4]{boucksom2010monge} gives
$$\int_{D_j}\MA_\theta(u)\ge\int_{D_j}\MA_\theta(v_j),$$
where $D_j=\{u<v_j\}\subset B_j$. By $\MA_\theta(u)=F\omega^n$, we obtain
\begin{equation*}
 \int_{D_j}F\omega^n
 \ge 2\int_{D_j}F\omega^n+t^nb_j\int_{D_j}G\omega^n.
\end{equation*}
Both terms on the right-hand side are nonnegative. Hence
\begin{equation*}
 \int_{D_j}F\omega^n=0,
 \qquad
 \int_{D_j}G\omega^n=0.
\end{equation*}
It follows that $\MA_\theta(u)(\{u<v_j\})=0$, hence $u\geq v_j$ by~\cite[Corollary 2.5]{boucksom2010monge}.


By the definitions of $v_j$ and $v_j\le u$, we obtain
$$(1-t)(u_j-u)\le t(u-w_j)+(M+1)t\le (C+M+1)t.$$
Since $u\le0$ and $w_j\ge-C$, it follows that
$$0\le u_j-u\le \frac{t}{1-t}(C+M+1).$$
For $0<t<1/2$, the right-hand side is at most $2(C+M+1)t$. Thus, for each fixed $t$, each sufficiently large $j$ satisfies
$$0\le u_j-u\le 2(C+M+1)t.$$
Given $\varepsilon>0$, choose $t>0$ so small that $2(C+M+1)t<\varepsilon$, and then take $j$ sufficiently large for this $t$. This shows that $u_j\to u$ uniformly on $X$.
\end{proof}

Let $\theta$ be a smooth closed semipositive real $(1,1)$-form of positive volume. In \cite{guedj2019plurisubharmonic}, Guedj, Lu, and Zeriahi proved that the continuity of the envelopes $P_\theta(h)$ for all $h\in C^0(X,\R)$ is equivalent both to the continuous decreasing approximation property for $\theta$-plurisubharmonic functions and to the continuity of normalized solutions of the Monge--Amp\`ere equation with bounded density. Recall that for $h\in C^0(X,\R)$,
$$P_\theta(h)=\bigl(\sup\{v\in\PSH(X,\theta):v\le h\}\bigr)^*,$$
where the star denotes upper semicontinuous regularization.

\begin{proposition}{\rm (\cite[Theorem~3.8]{guedj2019plurisubharmonic})}\label{prop:equivalence}
The following conditions are equivalent:
\begin{enumerate}
 \item $P_\theta(h)$ is continuous on $X$ for every smooth $h$;
 \item for every $1<p<\infty$ and every $0\le F\in L^p(X,\omega^n)$ with $\int_XF\omega^n=m$, the normalized solution of \eqref{eq:cma} is continuous on $X$.
\end{enumerate}
\end{proposition}
\begin{proof}
 Assume (1) and let $u$ be the solution in (2). Take smooth functions
$h_j\searrow u$. Then $u\leq P_\theta(h_j)\leq h_j$, so $P_\theta(h_j)$
decreases to $u$. By Lemma~\ref{lem:monotone} the convergence is uniform,
and $u$ is continuous.

Conversely, assume (2) and fix a smooth $h$. Since $\theta\geq0$,
$\min_X h\leq P_\theta(h)\leq h$. The contact-set identity
\cite[Corollary~3.4(i)]{di2021-contact} gives
\[
 \MA_\theta(P_\theta(h))=\mathbf{1}_{\{P_\theta(h)=h\}}(\theta+\ddc h)^n.
\]
This positive measure has bounded density with respect to $\omega^n$ and
mass $m$ since the potential is bounded. Applying (2) after subtracting
$\sup_X P_\theta(h)$ gives the desired continuity.
\end{proof}

\subsection{Oscillation at a contracted fiber}\label{sec:gluing}

\begin{lemma}\label{lem:contract}
Let $Y$ be a compact connected component of $E$. Suppose that a neighborhood $W$ of $Y$ admits a proper modification $\pi:W\to V$ onto a normal complex space $V$ such that, for some point $y\in V$, one has $\pi^{-1}(y)=Y$ and $\pi$ maps $W\setminus Y$ biholomorphically onto $V\setminus\{y\}$. Assume that on a neighborhood of $Y$ there exists a continuous function $q$ satisfying
\begin{equation*}
 q\ge0,\qquad q|_Y=0,\qquad \ddc q\ge\theta
\end{equation*}
in the sense of currents. Let $\varphi$ be a bounded solution of \eqref{eq:cma} which is continuous on $W\setminus Y$. Then $\varphi$ is constant on $Y$ and continuous at every point of $Y$.
\end{lemma}

\begin{proof}
\textbf{Step 1. Descent to the point $y$.}
Note that $q$ is continuous near $Y$ and $Y$ is compact, then $q$ is bounded on some neighborhood of $Y$. By properness of $\pi$, after shrinking $V$ contains $y$, we may assume that $\pi^{-1}(V)$ is contained in this neighborhood. On a coordinate chart, write $\theta=\ddc g$. Then $\varphi+g$ and $q-g$ are plurisubharmonic. Moreover,
$$\ddc (\varphi+q)=(\theta+\ddc\varphi)+(\ddc q-\theta)\ge0,$$
which means that the function $v=\varphi+q$ is plurisubharmonic and bounded near $Y$. Since $\pi$ maps $W\setminus Y$ biholomorphically onto $V\setminus\{y\}$, the function $v$ descends to a function $\hat v$ on $V\setminus\{y\}$ defined by
$$\hat v(\pi(x))=v(x)\qquad\text{for every }x\in W\setminus Y.$$
Hence $\hat v$ is plurisubharmonic on $V\setminus\{y\}$. After shrinking $V$ about $y$, we may assume that $\hat v$ is bounded on $V\setminus\{y\}$. Since $V$ is normal, it is locally irreducible at $y$. Define $\widetilde v=\hat v$ on $V\setminus\{y\}$ and
$$\widetilde v(y)=\limsup_{V\setminus\{y\}\ni z\to y}\hat v(z).$$
By \cite[Th\'eor\`eme~1.7]{demailly1985measures}, the function $\widetilde v$ is plurisubharmonic on $V$.

Since $\widetilde v$ is plurisubharmonic on $V$ and $\pi$ is holomorphic, the composition $\widetilde v\circ\pi$ is plurisubharmonic on $\pi^{-1}(V)$. The function $v=\varphi+q$ is plurisubharmonic on this set as well. As $\pi$ maps $\pi^{-1}(V)\setminus Y$ biholomorphically onto $V\setminus\{y\}$ and $\widetilde v=\hat v$ on $V\setminus\{y\}$, it follows that $\widetilde v\circ\pi=v$ on $\pi^{-1}(V)\setminus Y$.

Since $Y$ is a proper complex analytic subset of the complex manifold $\pi^{-1}(V)$, it is closed and has an empty interior. Hence $\pi^{-1}(V)\setminus Y$ is dense in $\pi^{-1}(V)$ and $Y$ has Lebesgue measure zero. The two functions coincide on $\pi^{-1}(V)\setminus Y$ and can differ only on $Y$, which has Lebesgue measure zero. Therefore, they agree almost everywhere on $\pi^{-1}(V)$. 
By mean value property of plurisubharmonic, we obtain
$$\widetilde v\circ\pi=v=\varphi+q,~~~\text{on}~~ \pi^{-1}(V).$$
For $x\in Y$, we have $q(x)=0$ and $\pi(x)=y$. Hence
$$\varphi(x)=v(x)=\widetilde v(\pi(x))=\widetilde v(y).$$
Therefore, $\varphi$ is constant on $Y$, with value $\widetilde v(y)$.

\textbf{Step 2. Approximation on a neighborhood of the fiber.}
Choose a local embedding $\iota:(V,y)\hookrightarrow B\subset\C^N$, where $B$ is a Euclidean ball. By \cite[Section~1.5 and Theorem~5.3.1]{fornaess1980levi}, after shrinking $B$ if necessary, we may assume that $\widetilde v|_V$ is the restriction to $V$ of a plurisubharmonic function $U$ on $B$. 
Since \(\widetilde v\) is bounded, we may replace \(U\) by \(\max\{U,-M\}\) for a sufficiently large constant \(M\), and shrink
$B$ to obtain a bounded extension.
We may also assume that $\pi^{-1}(V\cap B)$ lies in a neighborhood of $Y$ on which $q$ is defined and bounded.

By \cite[Theorem~5.5]{fornaess1980levi}, there exists a sequence of smooth plurisubharmonic functions $U_j$ on a fixed smaller ball $B'\Subset B$, for $j\in\mathbb{N}$ such that $U_j$ decreases to $U$ on $B'$. Since $\iota$ is defined on $V\cap B'$ and $\pi$ maps $\pi^{-1}(V\cap B')$ to $V\cap B'$, so the composition $U_j\circ\iota\circ\pi$ is well defined on $\pi^{-1}(V\cap B')$. Define
$$v_j=U_j\circ\iota\circ\pi \qquad\text{on }\pi^{-1}(V\cap B').$$
Note that $\iota\circ\pi$ is holomorphic, hence each $v_j$ is smooth and plurisubharmonic. Moreover, the sequence $v_j$ decreases to
$$U\circ\iota\circ\pi =\widetilde v\circ\pi =\varphi+q,~~~~\text{on}~\pi^{-1}(V\cap B').$$
Fix $\eta>0$. Since $q|_Y=0$ and $q$ is continuous near $Y$, there exists an open neighborhood $U$ of $Y$ such that
$$U\Subset \pi^{-1}\bigl(\iota^{-1}(B')\bigr),\qquad q<\eta\quad\text{on }\overline U.$$
Choose an open neighborhood $D$ of $Y$ with
$Y\subset D\Subset U.$
Then
\begin{equation*}
Y\subset D\Subset\pi^{-1}(\iota^{-1}(B')),
\qquad
q<\eta\quad\text{on }\overline D.
\end{equation*}
Moreover, since $Y\subset D$ and $D$ is open, we have $\partial D\cap Y=\varnothing$. Hence $\partial D$ is a compact subset of $W\setminus Y$, and $\varphi$ is continuous on a neighborhood of $\partial D$. On $\partial D$, the sequence $v_j$ decreases pointwise to the continuous function $\varphi+q$. By Dini's theorem, the convergence is uniform on $\partial D$.

Since $q<\eta$ on $\partial D$, it follows that, for all sufficiently large $j$,
\begin{equation*}
v_j<\varphi+q+\eta<\varphi+2\eta
\qquad\text{on }\partial D,
\end{equation*}
and therefore
\begin{equation*}
v_j-2\eta<\varphi\qquad\text{on }\partial D.
\end{equation*}
For each such $j$, this inequality persists on a neighborhood of $\partial D$ by continuity. Define
\begin{equation*}
u_j=
\begin{cases}
\max\{\varphi,v_j-2\eta\} & \text{on }D,\\
\varphi & \text{on }X\setminus D.
\end{cases}
\end{equation*}
Since $\theta\ge0$, the plurisubharmonic function $v_j-2\eta$ is also $\theta$-plurisubharmonic on $D$. Its maximum with $\varphi$ agrees with $\varphi$ near $\partial D$, so $u_j$ is a bounded $\theta$-plurisubharmonic function on $X$. On $D$, we have
$$\max\{\varphi,v_j-2\eta\}\to\max\{\varphi,\varphi+q-2\eta\}=\varphi,$$
where the last equality follows from $q<\eta$. Since $u_j=\varphi$ on $X\setminus D$, it follows that $u_j\to\varphi$ on $X$.

\textbf{Step 3. Oscillation at $Y$.}
For this $\eta$, Lemma~\ref{lem:monotone} gives
$$\|u_j-\varphi\|_\infty<\eta$$
for $j\geq j_0$ sufficiently large. On $D$, for $j\geq j_0$, we have $u_j=\max\{\varphi,v_j-2\eta\}$, hence
$$v_j-2\eta\le u_j\le\varphi+\eta.$$
Since $q\ge0$, we also have
$$v_j\ge\varphi+q\ge\varphi.$$
Combining these inequalities gives
\begin{equation}\label{eq:fiber-comparison}
 v_j-3\eta\le\varphi\le v_j
 \qquad\text{on }D.
\end{equation}
For $x\in Y$ and $B_\omega(x,r)\subset D$, inequality \eqref{eq:fiber-comparison} yields
$$\osc_{B_\omega(x,r)}\varphi \le \osc_{B_\omega(x,r)}v_j+3\eta.$$
Letting $r\to0$ and using the continuity of $v_j$, we obtain
$$\limsup_{r\to0}\osc_{B_\omega(x,r)}\varphi\le3\eta.$$
Since $\eta$ is taken arbitrarily, the continuity of $\varphi$ is obtained.
\end{proof}

\section{Continuity along the null locus}

This section is devoted to
the proof of Theorem~\ref{thm:surface}, which will be divided into four steps. Since the case $E=\varnothing$ is trivial, we only treat the case that $E$ is not empty.

\textbf{Step 1. Resolution of the null curves.}
Since the class $[\theta]$ is nef and big, by \cite[Theorem 3.17]{boucksom2004divisorial} and \cite[Theorem~1.1]{collins2015kahler}, we have that $E$ is an analytic set and
$$E=X\setminus\Amp([\theta])=\bigcup_{\int_C\theta=0} C,$$
where the union is over all  irreducible curves $C\subset X$ where $[\theta]$ integrates to zero. As a compact analytic subset of the surface $X$, it has finitely many irreducible components, so there are only finitely many such curves. By \eqref{eq:ampleholder}, $\varphi$ is continuous on every compact subset of $\Amp([\theta])=X\setminus E$, hence on $X\setminus E$. 


Let $\sigma:\widehat X\to X$ be a composition of point blowups over $E$ such that the reduced inverse image of $E$ has simple normal crossings. Let $C\subset\widehat X$ be an irreducible curve. If $C$ is contracted by $\sigma$, then $C\subset\sigma^{-1}(E)$ and $\int_C\sigma^*\theta=0$. Otherwise, $C$ is the strict transform of the irreducible curve $\sigma(C)$, which we denote by $D$. Then the projection formula gives
$$\int_C\sigma^*\theta=\int_D\theta.$$
Since $E$ is the union of the null curves of $\theta$, the null curves of $\sigma^*\theta$ are exactly the curves contracted by $\sigma$ and the strict transforms of the null curves of $\theta$. Therefore the null curves of $\sigma^*\theta$ are precisely the irreducible components of $\sigma^{-1}(E)$.



Fix a K\"ahler metric $\widehat\omega$ on $\widehat X$. Set $$J:=\sigma^*\omega^2/\widehat\omega^2.$$
Then $J$ is a smooth nonnegative function on $\widehat X$ with $\|J\|_\infty<\infty$, and $J$ vanishes along the exceptional divisor. We define $(F\circ\sigma)J$ to be zero on the exceptional divisor. Fix $p>1$. Since $\sigma$ is biholomorphic away from the exceptional divisor, 
then we have
$$\int_{\widehat X}|(F\circ\sigma)J|^p\,\widehat\omega^2\le \|J\|_\infty^{p-1}
\int_{\widehat X}(|F|^p\circ\sigma)J\,\widehat\omega^2
=\|J\|_\infty^{p-1}\int_X |F|^p\,\omega^2.$$
On $\widehat X\setminus \sigma^{-1}(E)$, $\sigma$ is biholomorphic and \eqref{eq:cma} gives
$$\bigl(\sigma^*\theta+\ddc(\varphi\circ\sigma)\bigr)^2
=(F\circ\sigma)J\,\widehat\omega^2.$$
We claim that this identity holds on $\widehat X$. 
The right-hand side is absolutely continuous with respect to $\widehat\omega^2$, which gives no mass to the proper analytic subset $\sigma^{-1}(E)$. Since $\varphi\circ\sigma$ is a bounded $\sigma^*\theta$-plurisubharmonic function, the left-hand side, understood in the Bedford--Taylor sense \cite{bedford1982new}, also gives no mass to $\sigma^{-1}(E)$. This proves the claim.

In the local argument below, we use the notation $X,\theta,\varphi$ for $\widehat X,\sigma^*\theta,\varphi\circ\sigma$.

\textbf{Step 2. A divisor with negative intersection on each branch.}
Let $Y=C_1\cup\cdots\cup C_k$ be a connected component of the union of the null curves, with irreducible components $C_1,\ldots,C_k$. Let $A=\sum_i a_iC_i$ be a nonzero effective real divisor supported on $Y$, where $a_i\ge0$ and not all $a_i$ vanish. Hence $$\int_A\omega=\sum_i a_i\int_{C_i}\omega>0.$$
In particular, the class $[A]$ is nonzero. Since $\int_{C_i}\theta=0$ for every $i$, we have $[A]\cdot[\theta]=0$, so $[A]$ lies in $[\theta]^\perp$. Since $[\theta]^2>0$, the Hodge index theorem \cite[Corollary IV.2.16]{barth2004compact} implies that the intersection form is negative definite on $[\theta]^\perp$. Thus,
$$A^2<0.$$
Assume that $A$ and $B$ are effective rational divisors with no common component and that distinct irreducible components of the simple normal crossing curve $Y$ intersect nonnegatively. Then $A\cdot B\ge0$, and
$$(A-B)^2=A^2+B^2-2A\cdot B<0.$$
Consequently, every nonzero real class in the span of $[C_1],\dots,[C_k]$ has a negative self-intersection. Equivalently, the intersection matrix $(C_i\cdot C_j)$ is negative definite. In particular, the classes $[C_1],\dots,[C_k]$ are linearly independent.

Since the intersection matrix has integral entries, there is a unique rational divisor $D_0$ supported on $Y$ satisfying
$$D_0\cdot C_i=-1,\qquad 1\le i\le k.$$
Write $D_0=A-B$. If $B=\sum_i b_iC_i\ne0$, then
$$D_0\cdot B=-\sum_i b_i<0.$$
On the other hand, $A\cdot B\ge0$ and $B^2<0$, so
$$D_0\cdot B=A\cdot B-B^2>0,$$
a contradiction. Thus $B=0$, and $D_0$ is effective. We claim that every $C_i$ occurs in $D_0$. Indeed, if $C_i$ were not contained in the support of $D_0$, then, writing
$$D_0=\sum_{j=1}^k a_jC_j$$
with $a_j\ge0$ and $a_i=0$, we have
$$D_0\cdot C_i =\sum_{j\ne i}a_j\,C_j\cdot C_i \ge0.$$
This contradicts $D_0\cdot C_i=-1$.

From the above, we assume that there exist $m_i>0$ such that
$$D=\sum_{i=1}^k m_iC_i,~~~~D\cdot C_i<0, \qquad\forall\, i.$$
Put $L=\mathcal O_X(-D)$. Then
$$\deg(L|_{C_i})=-D\cdot C_i>0,\qquad\forall\, i.$$
Since $Y$ is a reduced compact curve with simple normal crossings, the ampleness criterion for reduced compact curves shows that $L|_Y$ is ample. In particular, $c_1(L)|_Y$ is positive. By \cite[Proposition~3.3(i)]{demailly2004numerical}, the line bundle $L$ admits a smooth Hermitian metric whose curvature is positive on a neighborhood of $Y$.

\textbf{Step 3. An estimate across the divisor.}
Suppose that $Y$ has normal crossings. Endow $\mathcal O_X(D)$ with the dual of the Hermitian metric on $\mathcal O_X(-D)$ constructed above, and let $s_D$ be its
canonical section. Fix $0<\lambda\leq (2\max_i m_i)^{-1}.$ We prove that there exists a constant $C>0$, depending on
$\lambda$, such that
\begin{equation}\label{eq:sncdomination}
 C\ddc|s_D|^{2\lambda}\ge\theta \qquad
\end{equation} \text{on a neighborhood of} $Y$.
Let $e$ be a local holomorphic frame of $\mathcal O_X(D)$ and put $g=\log|e|^2$. The choice of the dual metric gives $\ddc g>0$. On the complement of $Y$,
$$\ddc |s_D|^{2\lambda}=|s_D|^{2\lambda}\bigl(\lambda\ddc g+\lambda^2\sqrt{-1}\,\partial\log|s_D|^2\wedge\bar\partial\log|s_D|^2\bigr),$$
where the norm is taken with respect to the dual metric.

Since $\theta\ge0$ and $\int_{C_i}\theta=0$, we have $\theta|_{C_i}=0$ for every $i$. At a crossing, choose the coordinates $(z,w)$ and a frame $e$ such that $s_D=z^aw^be$, with $|z|,|w|<1$. Then
$$\theta_{z\bar z}(z,0)=0,\qquad\theta_{w\bar w}(0,w)=0.$$
Since each diagonal coefficient is smooth and nonnegative, its first derivatives in the normal variable vanish along the corresponding branch. Taylor's formula therefore gives, after shrinking the neighborhood if necessary,
$$0\le\theta_{z\bar z}\le C|w|^2, \qquad 0\le\theta_{w\bar w}\le C|z|^2,$$
where $C$ is a constant. Combining these estimates with the Cauchy--Schwarz inequality,
we obtain
\begin{equation}\label{eq: theta}
    \theta(\xi,\bar\xi)\le C\bigl(|w|^2|\xi_z|^2+|z|^2|\xi_w|^2 \bigr)
\end{equation}
for every $\xi=(\xi_z,\xi_w)$. On the region $0<|w|\le|z|<1$, the identity
$$bz\xi_w=zw\bigl(\partial\log|s_D|^2-\partial g\bigr)(\xi)-aw\xi_z$$
together with the boundedness of $\partial g$ gives
$$|z|^2\,|\xi_w|^2\le C|w|^2\left(|\partial\log|s_D|^2(\xi)|^2+|\xi|^2\right).$$
Combining this with \eqref{eq: theta}, we obtain
$$\theta(\xi,\bar\xi)\le C|w|^2\left(|\xi|^2+|\partial\log|s_D|^2(\xi)|^2\right).$$
Since $\lambda(a+b)\le1$, it follows that
$$|s_D|^{2\lambda}=e^{\lambda g}|z|^{2a\lambda}|w|^{2b\lambda}\ge c|w|^{2\lambda(a+b)}
\ge c|w|^2.$$
Combining this estimate with the lower bound for $\ddc|s_D|^{2\lambda}$ proves \eqref{eq:sncdomination} on this region. This completes the argument on the region \(|w|\leq|z|\). The other region is symmetric.

At a smooth point of $Y$, choose local coordinates $(z,w)$ such that $Y = \{w = 0\}$ is near this point. Let $s_D=w^be$. The same Taylor expansion argument, together with semipositivity, yields
$$\theta(\xi,\bar\xi)\le C\bigl(|w|^2|\xi_z|^2+|\xi_w|^2\bigr).$$
Using
$$b\xi_w=w\bigl(\partial\log|s_D|^2-\partial g\bigr)(\xi),\qquad|s_D|^{2\lambda}=e^{\lambda g}|w|^{2b\lambda}\ge c|w|^2,$$
we obtain \eqref{eq:sncdomination} at a smooth point of $Y$.

On a neighborhood of $Y$, write $\theta=\ddc h$ locally. The function $C|s_D|^{2\lambda}-h$ is continuous and plurisubharmonic away from $Y$. By the removable singularities theorem for plurisubharmonic functions, it extends across $Y$ as a plurisubharmonic function. Hence \eqref{eq:sncdomination} holds in the sense of currents on a neighborhood of $Y$.

\textbf{Step 4. Continuity.}
By Grauert's criterion \cite[pp.~366--367]{grauert1962} (see also \cite[Theorem III.2.1]{barth2004compact}), there exist a neighborhood $W$ of $Y$, a normal surface $V$, and a proper modification $\pi:W\to V$ contracting $Y$ to a point $y$ and biholomorphic from $W\setminus Y$ onto $V\setminus\{y\}$; see also \cite[Proposition~2.4]{collins2015kahler}. Shrinking this neighborhood, if necessary, we may assume that it is disjoint from all other connected components of $E$. By the continuity of $\varphi$ on $X\setminus E$ established in Step~1, we see that the potential $\varphi$ is continuous on $W\setminus Y$. Since the function $q=C|s_D|^{2\lambda}$ vanishes on $Y$ and satisfies \eqref{eq:sncdomination}, by Lemma~\ref{lem:contract}, \(\varphi\) is continuous at every point of \(Y\). Applying the preceding argument to each connected component of the reduced inverse image of $E$, we conclude that $\varphi\circ\sigma$ is continuous on $\widehat X$. The map $\sigma$ is a proper surjection between compact Hausdorff spaces, hence is closed and continuous. A closed continuous surjection is a quotient map. Since $\varphi\circ\sigma$ is continuous, the quotient property implies that $\varphi$ is continuous on $X$.

Proposition~\ref{prop:equivalence} now yields the continuity of $P_\theta(h)$ for all smooth $h$. For general $h\in C^0(X,\R)$, choose smooth functions $h_j$ converging to $h$ uniformly on $X$. Since $P_\theta$ is monotone in the obstacle and satisfies $P_\theta(k+c)=P_\theta(k)+c$, we have
$$\|P_\theta(h_j)-P_\theta(h)\|_\infty\le\|h_j-h\|_\infty.$$
Hence $P_\theta(h_j)\to P_\theta(h)$ uniformly on $X$. Each $P_\theta(h_j)$ is continuous, so $P_\theta(h)$ is also continuous. This completes the proof. \qed

 \bibliographystyle{alpha}
	\bibliography{bibfile}

@book {barth2004compact,
    AUTHOR = {Barth, W. P. and Hulek, K. and Peters, C. A. M. and
              Van de Ven, A.},
     TITLE = {Compact complex surfaces},
    SERIES = {Ergebnisse der Mathematik und ihrer Grenzgebiete. 3. Folge. A
              Series of Modern Surveys in Mathematics [Results in
              Mathematics and Related Areas. 3rd Series. A Series of Modern
              Surveys in Mathematics]},
    VOLUME = {4},
   EDITION = {Second},
 PUBLISHER = {Springer-Verlag, Berlin},
      YEAR = {2004},
     PAGES = {xii+436},
      ISBN = {3-540-00832-2},
   MRCLASS = {14Jxx (14-02 32-02 32J15 57R57)},
  MRNUMBER = {2030225},
MRREVIEWER = {I. Dolgachev},
       DOI = {10.1007/978-3-642-57739-0},
       URL = {https://doi.org/10.1007/978-3-642-57739-0},
}

@article {bedford1982new,
    AUTHOR = {Bedford, E. and Taylor, B. A.},
     TITLE = {A new capacity for plurisubharmonic functions},
   JOURNAL = {Acta Math.},
  FJOURNAL = {Acta Mathematica},
    VOLUME = {149},
      YEAR = {1982},
    NUMBER = {1-2},
     PAGES = {1--40},
      ISSN = {0001-5962},
   MRCLASS = {32F05 (31C10 32C30)},
MRREVIEWER = {Guy Laville},
       DOI = {10.1007/BF02392348},
       URL = {https://doi.org/10.1007/BF02392348},
}

@article {berman2013variational,
    AUTHOR = {Berman, R. J. and Boucksom, S. and Guedj, V.
              and Zeriahi, A.},
     TITLE = {A variational approach to complex {M}onge-{A}mp\`ere equations},
   JOURNAL = {Publ. Math. Inst. Hautes \'{E}tudes Sci.},
  FJOURNAL = {Publications Math\'{e}matiques. Institut de Hautes \'{E}tudes
              Scientifiques},
    VOLUME = {117},
      YEAR = {2013},
     PAGES = {179--245},
      ISSN = {0073-8301},
   MRCLASS = {32W20 (32Q15 32U05 35J93 53C55)},
  MRNUMBER = {3090260},
MRREVIEWER = {Rafa\l  Czy\.{z}},
       DOI = {10.1007/s10240-012-0046-6},
       URL = {https://doi.org/10.1007/s10240-012-0046-6},
}

@article {berman2014kahler,
    AUTHOR = {Berman, R. J. and Guenancia, H.},
     TITLE = {K\"{a}hler-{E}instein metrics on stable varieties and log
              canonical pairs},
   JOURNAL = {Geom. Funct. Anal.},
  FJOURNAL = {Geometric and Functional Analysis},
    VOLUME = {24},
      YEAR = {2014},
    NUMBER = {6},
     PAGES = {1683--1730},
      ISSN = {1016-443X},
   MRCLASS = {53C25 (14C20 32Q20 53C55)},
  MRNUMBER = {3283927},
MRREVIEWER = {V. V. Chueshev},
       DOI = {10.1007/s00039-014-0301-8},
       URL = {https://doi.org/10.1007/s00039-014-0301-8},
}

@article {berman2019kahler,
    AUTHOR = {Berman, R. J. and Boucksom, S. and Eyssidieux,
              P. and Guedj, V. and Zeriahi, A.},
     TITLE = {K\"{a}hler-{E}instein metrics and the {K}\"{a}hler-{R}icci flow on log
              {F}ano varieties},
   JOURNAL = {J. Reine Angew. Math.},
  FJOURNAL = {Journal f\"{u}r die Reine und Angewandte Mathematik. [Crelle's
              Journal]},
    VOLUME = {751},
      YEAR = {2019},
     PAGES = {27--89},
      ISSN = {0075-4102},
   MRCLASS = {53C55 (53C25 53C44)},
  MRNUMBER = {3956691},
MRREVIEWER = {Kai Zheng},
       DOI = {10.1515/crelle-2016-0033},
       URL = {https://doi.org/10.1515/crelle-2016-0033},
}

@article {boucksom2004divisorial,
    AUTHOR = {Boucksom, S.},
     TITLE = {Divisorial {Z}ariski decompositions on compact complex
              manifolds},
   JOURNAL = {Ann. Sci. \'{E}cole Norm. Sup. (4)},
  FJOURNAL = {Annales Scientifiques de l'\'{E}cole Normale Sup\'{e}rieure. Quatri\`eme
              S\'{e}rie},
    VOLUME = {37},
      YEAR = {2004},
    NUMBER = {1},
     PAGES = {45--76},
      ISSN = {0012-9593},
   MRCLASS = {32J18 (32C30)},
  MRNUMBER = {2050205},
MRREVIEWER = {Adam Gregory Harris},
       DOI = {10.1016/j.ansens.2003.04.002},
       URL = {https://doi.org/10.1016/j.ansens.2003.04.002},
}

@article {boucksom2010monge,
    AUTHOR = {Boucksom, S. and Eyssidieux, P. and Guedj,
              V. and Zeriahi, A.},
     TITLE = {Monge-{A}mp\`ere equations in big cohomology classes},
   JOURNAL = {Acta Math.},
  FJOURNAL = {Acta Mathematica},
    VOLUME = {205},
      YEAR = {2010},
    NUMBER = {2},
     PAGES = {199--262},
      ISSN = {0001-5962},
   MRCLASS = {32U40 (32Q20 32U15 32W20)},
  MRNUMBER = {2746347},
MRREVIEWER = {S\l awomir Dinew},
       DOI = {10.1007/s11511-010-0054-7},
       URL = {https://doi.org/10.1007/s11511-010-0054-7},
}

@article {coman2013extension,
    AUTHOR = {Coman, Dan and Guedj, Vincent and Zeriahi, Ahmed},
     TITLE = {Extension of plurisubharmonic functions with growth control},
   JOURNAL = {J. Reine Angew. Math.},
  FJOURNAL = {Journal f\"{u}r die Reine und Angewandte Mathematik. [Crelle's
              Journal]},
    VOLUME = {676},
      YEAR = {2013},
     PAGES = {33--49},
      ISSN = {0075-4102},
   MRCLASS = {32U05 (32D15)},
  MRNUMBER = {3028754},
MRREVIEWER = {A. Yu. Rashkovski\u{\i}},
       DOI = {10.1515/crelle.2011.185},
       URL = {https://doi.org/10.1515/crelle.2011.185},
}

@article {collins2015kahler,
    AUTHOR = {Collins, T. C. and Tosatti, V.},
     TITLE = {K\"{a}hler currents and null loci},
   JOURNAL = {Invent. Math.},
  FJOURNAL = {Inventiones Mathematicae},
    VOLUME = {202},
      YEAR = {2015},
    NUMBER = {3},
     PAGES = {1167--1198},
      ISSN = {0020-9910},
   MRCLASS = {32J25 (32Q15 32U40 53C55)},
  MRNUMBER = {3425388},
MRREVIEWER = {Jian Xiao},
       DOI = {10.1007/s00222-015-0585-9},
       URL = {https://doi.org/10.1007/s00222-015-0585-9},
}

@article {darvas2018singularity,
    AUTHOR = {Darvas, T. and Di{ }Nezza, E. and Lu, C. H.},
     TITLE = {On the singularity type of full mass currents in big
              cohomology classes},
   JOURNAL = {Compos. Math.},
  FJOURNAL = {Compositio Mathematica},
    VOLUME = {154},
      YEAR = {2018},
    NUMBER = {2},
     PAGES = {380--409},
      ISSN = {0010-437X},
   MRCLASS = {32W20 (32Q15 32U05 53C55)},
  MRNUMBER = {3738831},
MRREVIEWER = {Vincent Guedj},
       DOI = {10.1112/S0010437X1700759X},
       URL = {https://doi.org/10.1112/S0010437X1700759X},
}

@article {darvas2018monotonicity,
    AUTHOR = {Darvas, T. and Di{ }Nezza, E. and Lu, C. H.},
     TITLE = {Monotonicity of nonpluripolar products and complex
              {M}onge-{A}mp\`ere equations with prescribed singularity},
   JOURNAL = {Anal. PDE},
  FJOURNAL = {Analysis \& PDE},
    VOLUME = {11},
      YEAR = {2018},
    NUMBER = {8},
     PAGES = {2049--2087},
      ISSN = {2157-5045},
   MRCLASS = {32W20 (32Q15 32Q20 32U05 35J96)},
  MRNUMBER = {3812864},
MRREVIEWER = {S\l awomir Ko\l odziej},
       DOI = {10.2140/apde.2018.11.2049},
       URL = {https://doi.org/10.2140/apde.2018.11.2049},
}

@article {demailly1985measures,
    AUTHOR = {Demailly, Jean-Pierre},
     TITLE = {Mesures de {M}onge-{A}mp\`ere et caract\'{e}risation g\'{e}om\'{e}trique des
              vari\'{e}t\'{e}s alg\'{e}briques affines},
   JOURNAL = {M\'{e}m. Soc. Math. France (N.S.)},
  FJOURNAL = {M\'{e}moires de la Soci\'{e}t\'{e} Math\'{e}matique de France. Nouvelle S\'{e}rie},
    NUMBER = {19},
      YEAR = {1985},
     PAGES = {124},
      ISSN = {0037-9484},
   MRCLASS = {32H35 (32C10 32F05)},
  MRNUMBER = {813252},
MRREVIEWER = {G. M. Khenkin},
}

@article {demailly2004numerical,
    AUTHOR = {Demailly, J.-P. and Paun, M.},
     TITLE = {Numerical characterization of the {K}\"{a}hler cone of a compact
              {K}\"{a}hler manifold},
   JOURNAL = {Ann. of Math. (2)},
  FJOURNAL = {Annals of Mathematics. Second Series},
    VOLUME = {159},
      YEAR = {2004},
    NUMBER = {3},
     PAGES = {1247--1274},
      ISSN = {0003-486X},
   MRCLASS = {32J27 (32Q15)},
  MRNUMBER = {2113021},
MRREVIEWER = {Philippe P. Eyssidieux},
       DOI = {10.4007/annals.2004.159.1247},
       URL = {https://doi.org/10.4007/annals.2004.159.1247},
}

@article {demailly2010degenerate,
    AUTHOR = {Demailly, J.-P. and Pali, N.},
     TITLE = {Degenerate complex {M}onge-{A}mp\`ere equations over compact
              {K}\"{a}hler manifolds},
   JOURNAL = {Internat. J. Math.},
  FJOURNAL = {International Journal of Mathematics},
    VOLUME = {21},
      YEAR = {2010},
    NUMBER = {3},
     PAGES = {357--405},
      ISSN = {0129-167X},
   MRCLASS = {32Q20 (32J27 32W20)},
  MRNUMBER = {2647006},
MRREVIEWER = {V. Oproiu},
       DOI = {10.1142/S0129167X10006070},
       URL = {https://doi.org/10.1142/S0129167X10006070},
}

@article {demailly2014holder,
    AUTHOR = {Demailly, J.-P. and Dinew, S. and Guedj, V.
              and Pham, H. H. and Ko{\l}odziej, S. and Zeriahi,
              A.},
     TITLE = {H\"{o}lder continuous solutions to {M}onge-{A}mp\`ere equations},
   JOURNAL = {J. Eur. Math. Soc. (JEMS)},
  FJOURNAL = {Journal of the European Mathematical Society (JEMS)},
    VOLUME = {16},
      YEAR = {2014},
    NUMBER = {4},
     PAGES = {619--647},
      ISSN = {1435-9855},
   MRCLASS = {32W20 (32Q15 32U05 32U15 32U40 35B65 35J96 53C55)},
  MRNUMBER = {3191972},
MRREVIEWER = {Muhammed Ali Alan},
       DOI = {10.4171/JEMS/442},
       URL = {https://doi.org/10.4171/JEMS/442},
}

@article {eyssidieux2009singular,
    AUTHOR = {Eyssidieux, P. and Guedj, V. and Zeriahi, A.},
     TITLE = {Singular {K}\"{a}hler-{E}instein metrics},
   JOURNAL = {J. Amer. Math. Soc.},
  FJOURNAL = {Journal of the American Mathematical Society},
    VOLUME = {22},
      YEAR = {2009},
    NUMBER = {3},
     PAGES = {607--639},
      ISSN = {0894-0347},
   MRCLASS = {32Q20 (31C10 32J27 32Q25 32W20)},
  MRNUMBER = {2505296},
MRREVIEWER = {Zhou Zhang},
       DOI = {10.1090/S0894-0347-09-00629-8},
       URL = {https://doi.org/10.1090/S0894-0347-09-00629-8},
}

@article {eyssidieux2011viscosity,
    AUTHOR = {Eyssidieux, P. and Guedj, V. and Zeriahi, A.},
     TITLE = {Viscosity solutions to degenerate complex {M}onge-{A}mp\`ere
              equations},
   JOURNAL = {Comm. Pure Appl. Math.},
  FJOURNAL = {Communications on Pure and Applied Mathematics},
    VOLUME = {64},
      YEAR = {2011},
    NUMBER = {8},
     PAGES = {1059--1094},
      ISSN = {0010-3640},
   MRCLASS = {32W20 (32Q15 32Q25 35D40 35J96)},
  MRNUMBER = {2839271},
MRREVIEWER = {S\l awomir Dinew},
       DOI = {10.1002/cpa.20364},
       URL = {https://doi.org/10.1002/cpa.20364},
}

@incollection {eyssidieux2015continuous,
    AUTHOR = {Eyssidieux, P. and Guedj, V. and Zeriahi, A.},
     TITLE = {Continuous approximation of quasiplurisubharmonic functions},
 BOOKTITLE = {Analysis, complex geometry, and mathematical physics: in honor
              of {D}uong {H}. {P}hong},
    SERIES = {Contemp. Math.},
    VOLUME = {644},
     PAGES = {67--78},
 PUBLISHER = {Amer. Math. Soc., Providence, RI},
      YEAR = {2015},
   MRCLASS = {32U05 (32J27)},
  MRNUMBER = {3372461},
MRREVIEWER = {S\l awomir Dinew},
       DOI = {10.1090/conm/644/12787},
       URL = {https://doi.org/10.1090/conm/644/12787},
}

@article {fornaess1980levi,
    AUTHOR = {Forn{\ae}ss, J. E. and Narasimhan, R.},
     TITLE = {The {L}evi problem on complex spaces with singularities},
   JOURNAL = {Math. Ann.},
  FJOURNAL = {Mathematische Annalen},
    VOLUME = {248},
      YEAR = {1980},
    NUMBER = {1},
     PAGES = {47--72},
      ISSN = {0025-5831},
   MRCLASS = {32E10},
  MRNUMBER = {569410},
MRREVIEWER = {Peter Pflug},
       DOI = {10.1007/BF01349254},
       URL = {https://doi.org/10.1007/BF01349254},
}

@article {guedj2019plurisubharmonic,
    AUTHOR = {Guedj, V. and Lu, C. H. and Zeriahi, A.},
     TITLE = {Plurisubharmonic envelopes and supersolutions},
   JOURNAL = {J. Differential Geom.},
  FJOURNAL = {Journal of Differential Geometry},
    VOLUME = {113},
      YEAR = {2019},
    NUMBER = {2},
     PAGES = {273--313},
      ISSN = {0022-040X},
   MRCLASS = {32W20 (32Q15 32U05)},
  MRNUMBER = {4023293},
MRREVIEWER = {Eleonora Di Nezza},
       DOI = {10.4310/jdg/1571882428},
       URL = {https://doi.org/10.4310/jdg/1571882428},
}

@article {kolodziej1998complex,
    AUTHOR = {Ko{\l}odziej, S.},
     TITLE = {The complex {M}onge-{A}mp\`ere equation},
   JOURNAL = {Acta Math.},
  FJOURNAL = {Acta Mathematica},
    VOLUME = {180},
      YEAR = {1998},
    NUMBER = {1},
     PAGES = {69--117},
      ISSN = {0001-5962},
   MRCLASS = {32F07 (32C17 35J60)},
  MRNUMBER = {1618325},
MRREVIEWER = {M. Klimek},
       DOI = {10.1007/BF02392879},
       URL = {https://doi.org/10.1007/BF02392879},
}

@article {song2012canonical,
    AUTHOR = {Song, J. and Tian, G.},
     TITLE = {Canonical measures and {K}\"{a}hler-{R}icci flow},
   JOURNAL = {J. Amer. Math. Soc.},
  FJOURNAL = {Journal of the American Mathematical Society},
    VOLUME = {25},
      YEAR = {2012},
    NUMBER = {2},
     PAGES = {303--353},
      ISSN = {0894-0347},
   MRCLASS = {53C44 (32Q20 32W20 53C25)},
  MRNUMBER = {2869020},
MRREVIEWER = {Valentino Tosatti},
       DOI = {10.1090/S0894-0347-2011-00717-0},
       URL = {https://doi.org/10.1090/S0894-0347-2011-00717-0},
}

@article {yau1978ricci,
    AUTHOR = {Yau, S. T.},
     TITLE = {On the {R}icci curvature of a compact {K}\"{a}hler manifold and
              the complex {M}onge-{A}mp\`ere equation. {I}},
   JOURNAL = {Comm. Pure Appl. Math.},
  FJOURNAL = {Communications on Pure and Applied Mathematics},
    VOLUME = {31},
      YEAR = {1978},
    NUMBER = {3},
     PAGES = {339--411},
      ISSN = {0010-3640},
   MRCLASS = {53C55 (32C10 35J60)},
  MRNUMBER = {480350},
MRREVIEWER = {Robert E. Greene},
       DOI = {10.1002/cpa.3160310304},
       URL = {https://doi.org/10.1002/cpa.3160310304},
}

@article {ChoChoi25-continuity,
    AUTHOR = {Cho, Y.-W. L. and Choi, Y.-J.},
     TITLE = {Continuity of solutions to complex {M}onge--{A}mp\`ere
              equations on compact {K}\"ahler spaces},
   JOURNAL = {Math. Ann.},
  FJOURNAL = {Mathematische Annalen},
    VOLUME = {393},
      YEAR = {2025},
    NUMBER = {1},
     PAGES = {807--830},
      ISSN = {0025-5831,1432-1807},
   MRCLASS = {32W20 (14J17 32Q20 32U20)},
  MRNUMBER = {4966573},
       DOI = {10.1007/s00208-025-03268-6},
       URL = {https://doi.org/10.1007/s00208-025-03268-6},
}

@article{zhang2026complex,
  title={{Complex Monge-Ampere equation in Orlicz space and Diameter Bound}},
  author={Zhang, L. and Zhang, Z.},
  journal={\href{https://arxiv.org/abs/2601.09893}{arXiv:2601.09893}},
  year={2026}
}

@article{DangZhangZhou26-estimate-big,
 author={Dang, Q. T. and Zhang, L. and Zhou, B.},
  title={{Uniform estimates for complex Monge-Amp\`ere equations I: big cohomology classes}},
  journal={\href{http://arxiv.org/abs/2608.19600}{arXiv:2608.19600}},
  year={2026}}

@article {dinew2010satbility,
    AUTHOR = {Dinew, S. and Zhang, Z.},
     TITLE = {On stability and continuity of bounded solutions of degenerate
              complex {M}onge-{A}mp\`ere equations over compact {K}\"ahler
              manifolds},
   JOURNAL = {Adv. Math.},
  FJOURNAL = {Advances in Mathematics},
    VOLUME = {225},
      YEAR = {2010},
    NUMBER = {1},
     PAGES = {367--388},
      ISSN = {0001-8708,1090-2082},
   MRCLASS = {32W20 (32Q15)},
  MRNUMBER = {2669357},
MRREVIEWER = {Bianca\ Santoro},
       DOI = {10.1016/j.aim.2010.03.001},
       URL = {https://doi.org/10.1016/j.aim.2010.03.001},
}

@article{DangDoPham26-modulus-big,
 author={Dang, Q.-T. and Do, H.-S. and Pham, H. H.},
  title={{ Modulus of continuity of Monge--Ampère potentials in big cohomology classes}},
  journal={\href{https://arxiv.org/abs/2504.15763}{arXiv:2504.15763}, accepted in IUMJ},
  year={2025}}

@article {DiNezza2024-envelope,
    AUTHOR = {Di{ }Nezza, E. and Trapani, S.},
     TITLE = {The regularity of envelopes},
   JOURNAL = {Ann. Sci. \'Ec. Norm. Sup\'er. (4)},
  FJOURNAL = {Annales Scientifiques de l'\'Ecole Normale Sup\'erieure.
              Quatri\`eme S\'erie},
    VOLUME = {57},
      YEAR = {2024},
    NUMBER = {5},
     PAGES = {1347--1370},
      ISSN = {0012-9593,1873-2151},
   MRCLASS = {32J18},
  MRNUMBER = {4885807},
}

@article {dang2026-regularity,
    AUTHOR = {Dang, Q.-T.},
     TITLE = {{Regularity of solutions to Monge–Amp\`ere equations on compact Hermitian manifolds}},
   JOURNAL = {J. Lond. Math. Soc. (2)},
  FJOURNAL = {Journal of the London Mathematical Society. Second Series},
    VOLUME = {114},
      YEAR = {2026},
    NUMBER = {4},
     PAGES = {Paper No. e70746}
}

@article {grauert1962,
    AUTHOR = {Grauert, H.},
     TITLE = {{\"U}ber {M}odifikationen und exzeptionelle analytische
              {M}engen},
   JOURNAL = {Math. Ann.},
  FJOURNAL = {Mathematische Annalen},
    VOLUME = {146},
      YEAR = {1962},
     PAGES = {331--368},
      ISSN = {0025-5831,1432-1807},
   MRCLASS = {32.60 (32.22)},
  MRNUMBER = {137127},
MRREVIEWER = {S.\ Hitotumatu},
       DOI = {10.1007/BF01441136},
       URL = {https://doi.org/10.1007/BF01441136},
}

@article {DGG23-families,
    AUTHOR = {Di{ }Nezza, E. and Guedj, V. and Guenancia, H.},
     TITLE = {Families of singular {K}\"ahler-{E}instein metrics},
   JOURNAL = {J. Eur. Math. Soc. (JEMS)},
  FJOURNAL = {Journal of the European Mathematical Society (JEMS)},
    VOLUME = {25},
      YEAR = {2023},
    NUMBER = {7},
     PAGES = {2697--2762},
      ISSN = {1435-9855,1435-9863},
   MRCLASS = {32Q15 (14D06 32Q20)},
  MRNUMBER = {4612100},
MRREVIEWER = {Adam\ Gregory\ Harris},
       DOI = {10.4171/jems/1249},
       URL = {https://doi.org/10.4171/jems/1249},
}

@article {dang2022-continuity,
    AUTHOR = {Dang, Q.-T.},
     TITLE = {Continuity of {M}onge-{A}mp\`ere potentials in big cohomology
              classes},
   JOURNAL = {Int. Math. Res. Not. IMRN},
  FJOURNAL = {International Mathematics Research Notices. IMRN},
      YEAR = {2022},
    NUMBER = {14},
     PAGES = {11180--11201},
      ISSN = {1073-7928,1687-0247},
   MRCLASS = {32W20 (14D20 32Q20)},
  MRNUMBER = {4452450},
MRREVIEWER = {Rafa\l\ Czy\.z},
       DOI = {10.1093/imrn/rnab183},
       URL = {https://doi.org/10.1093/imrn/rnab183},
}

@article {dang2023-continuity,
    AUTHOR = {Dang, Q.-T.},
     TITLE = {Continuity of {M}onge-{A}mp\`ere potentials with prescribed
              singularities},
   JOURNAL = {J. Geom. Anal.},
  FJOURNAL = {Journal of Geometric Analysis},
    VOLUME = {33},
      YEAR = {2023},
    NUMBER = {10},
     PAGES = {Paper No. 318, 15},
      ISSN = {1050-6926,1559-002X},
   MRCLASS = {32W20 (32Q15 32U15)},
  MRNUMBER = {4619578},
MRREVIEWER = {Sibel\ \c Sahin},
       DOI = {10.1007/s12220-023-01388-6},
       URL = {https://doi.org/10.1007/s12220-023-01388-6},
}

@article {di2021-contact,
    AUTHOR = {Di{ }Nezza, E. and Trapani, S.},
     TITLE = {Monge-{A}mp\`ere measures on contact sets},
   JOURNAL = {Math. Res. Lett.},
  FJOURNAL = {Mathematical Research Letters},
    VOLUME = {28},
      YEAR = {2021},
    NUMBER = {5},
     PAGES = {1337--1352},
      ISSN = {1073-2780,1945-001X},
   MRCLASS = {32W20 (32Q15)},
  MRNUMBER = {4471711},
MRREVIEWER = {Chinh\ H.\ Lu},
       DOI = {10.4310/mrl.2021.v28.n5.a3},
       URL = {https://doi.org/10.4310/mrl.2021.v28.n5.a3},
}

@article {CTW18-regularity,
    AUTHOR = {Chu, J. and Tosatti, V. and Weinkove, B.},
     TITLE = {{$C^{1,1}$} regularity for degenerate complex
              {M}onge-{A}mp\`ere equations and geodesic rays},
   JOURNAL = {Comm. Partial Differential Equations},
  FJOURNAL = {Communications in Partial Differential Equations},
    VOLUME = {43},
      YEAR = {2018},
    NUMBER = {2},
     PAGES = {292--312},
      ISSN = {0360-5302,1532-4133},
   MRCLASS = {32Q15 (32W20 35J96 53C55)},
  MRNUMBER = {3777876},
MRREVIEWER = {Vamsi\ Pritham\ Pingali},
       DOI = {10.1080/03605302.2018.1446167},
       URL = {https://doi.org/10.1080/03605302.2018.1446167},
}

@article {GGZ23-continuity,
    AUTHOR = {Guedj, V. and Guenancia, H. and Zeriahi, A.},
     TITLE = {Continuity of singular {K}\"ahler-{E}instein potentials},
   JOURNAL = {Int. Math. Res. Not. IMRN},
  FJOURNAL = {International Mathematics Research Notices. IMRN},
      YEAR = {2023},
    NUMBER = {2},
     PAGES = {1355--1377},
      ISSN = {1073-7928,1687-0247},
   MRCLASS = {32Q20 (32W20)},
  MRNUMBER = {4537327},
MRREVIEWER = {Soufian\ Abja},
       DOI = {10.1093/imrn/rnab294},
       URL = {https://doi.org/10.1093/imrn/rnab294},
}

@article {zhang06-degenerate,
    AUTHOR = {Zhang, Z.},
     TITLE = {On degenerate {M}onge-{A}mp\`ere equations over closed
              {K}\"ahler manifolds},
   JOURNAL = {Int. Math. Res. Not.},
  FJOURNAL = {International Mathematics Research Notices},
      YEAR = {2006},
     PAGES = {Art. ID 63640, 18},
      ISSN = {1073-7928,1687-0247},
   MRCLASS = {32W20 (32Q15)},
  MRNUMBER = {2233716},
MRREVIEWER = {S\l awomir\ Ko\l odziej},
       DOI = {10.1155/IMRN/2006/63640},
       URL = {https://doi.org/10.1155/IMRN/2006/63640},
}

@article{tosatti26morse,
  title={{Transcendental Morse inequality on K\"ahler manifolds}},
  author={Tosatti, V.},
  journal={\href{https://arxiv.org/abs/2608.30153}{arXiv:2608.30153}},
  year={2026}
}

@article{Qin2026-approximation,
  title={{Smooth Approximation of \(\omega\)-Plurisubharmonic Functions and the Polar Locus of a Big Class}},
  author={Qin, X.},
  journal={\href{https://arxiv.org/abs/2612.39721v1}{arXiv:2612.39721v1}},
  year={2026}
}

\end{document}